\documentclass[11pt,letterpaper]{article}
\usepackage[T1]{fontenc}
\usepackage{lmodern}
\usepackage[margin=1in,headheight=14pt,headsep=16pt,footskip=30pt]{geometry}
\usepackage{amsmath,amssymb,amsthm,mathtools}
\usepackage{microtype}
\usepackage{fancyhdr}
\usepackage{xcolor}
\definecolor{ink}{RGB}{23,55,83}
\usepackage[colorlinks=true,allcolors=ink,bookmarksnumbered=true]{hyperref}
\hypersetup{
  pdftitle={A Counterexample to Mendel\textendash Naor Heat Smoothing for 1 < p < 2},
  pdfauthor={Steven Heilman and Paata Ivanisvili}
}
\ifdefined\pdfinfoomitdate \pdfinfoomitdate=1\fi
\ifdefined\pdftrailerid \pdftrailerid{}\fi
\ifdefined\pdfsuppressptexinfo \pdfsuppressptexinfo=15\fi

\newcommand{\R}{\mathbb R}
\newcommand{\T}{\mathbb T}
\newcommand{\E}{\mathbb E}
\newcommand{\Prob}{\mathbb P}
\newcommand{\norm}[1]{\left\lVert #1\right\rVert}
\newcommand{\doi}[1]{\mbox{\href{https://doi.org/#1}{doi:\nolinkurl{#1}}}}
\newtheorem{theorem}{Theorem}[section]
\newtheorem{lemma}[theorem]{Lemma}
\numberwithin{equation}{section}
\title{A Counterexample to Mendel--Naor\\Heat Smoothing for $1<p<2$}
\author{Steven Heilman and Paata Ivanisvili}
\date{}

\makeatletter
\renewcommand{\maketitle}{%
  \thispagestyle{plain}%
  \begin{center}
    {\LARGE\bfseries \@title\par}
    \vspace{0.75em}
    {\large \@author\par}
  \end{center}}
\makeatother

\begin{document}
\maketitle

\begin{abstract}
Mendel and Naor asked whether for every $1<p<\infty$ there exists $c_p>0$,
independent of $d$, such that
\[
 \norm{\Delta f}_p \ge c_p d\,\norm f_p
\]
for every real-valued function $f$ on the Hamming cube of any dimension
with all Fourier frequencies of $f$ having degree at least $d$, where $\Delta$ is the
cube Laplacian. For every $1<p<2$, we give counterexamples to this bound
and to its Ornstein--Uhlenbeck analogue in Gaussian space. As a corollary,
this disproves the heat smoothing conjectures in both settings for $1<p<2$.
\end{abstract}

\section{Introduction}

On the Hamming cube $\{-1,1\}^n$ with the uniform probability measure, write
$[n]=\{1,\ldots,n\}$ and
\[
 W_S(x)=\prod_{i\in S}x_i,\qquad
 f=\sum_{S\subseteq[n]}\widehat f(S)W_S,\qquad
 \widehat f(S)=\E[fW_S].
\]
For integers $1\le d\le n$, the \emph{$d$-tail space} consists of functions
$f$ with $\widehat f(S)=0$ for $|S|<d$. Write $x^{(i)}$ for $x$ with its
$i$th sign flipped. The positive Laplacian and heat semigroup are
\[
 \Delta f(x)=\frac12\sum_{i=1}^n\big(f(x)-f(x^{(i)})\big),\qquad
 P_t f=e^{-t\Delta}f=\sum_{S\subseteq[n]}e^{-t|S|}\widehat f(S)W_S.
\]
Since $\Delta W_S=|S|W_S$, orthogonality gives
$\norm{P_t f}_2\le e^{-td}\norm f_2$ on the $d$-tail, with equality on level $d$.

In their work on super-expanders, Mendel and Naor
\cite[Remark~5.5, (106) and (107)]{MN14} raised two questions.
Given $1<p<\infty$, do there exist constants $C_p,c_p>0$, independent of $n$
and $d$, such that every real-valued $f$ in the $d$-tail satisfies
\begin{align}
 \norm{\Delta f}_p &\ge C_p d\,\norm f_p, \label{eq:lower}\\
 \norm{P_t f}_p &\le e^{-c_p t d}\norm f_p\qquad(t\ge0)? \label{eq:smooth}
\end{align}
Their geometric applications led them to consider~\eqref{eq:lower}
for functions with values in a $K$-convex Banach space $X$.
For $1<K<\infty$ and $K(X)\le K$, they proved
$\norm{\Delta f}_{L^p(X)}\ge c(K,p)d^{\delta(K,p)}\norm f_{L^p(X)}$
for some $c(K,p)>0$ and $0<\delta(K,p)<1$, and asked whether one can
take $\delta=1$ \cite[Theorem~5.10 and Remark~5.12, (152)]{MN14}.
Here $K(X)$ is the supremum over $n$ of the norms of the first Walsh
level projection on $L^2(\{-1,1\}^n;X)$. As they emphasized, the question
was already open for $X=\R$.

The \emph{heat smoothing conjecture}~\eqref{eq:smooth} implies~\eqref{eq:lower}.
Indeed, $\Delta f$ lies in the same tail and $P_t f\to0$ as $t\to\infty$,
so under~\eqref{eq:smooth},
\begin{equation}\label{eq:integral}
 f=\int_0^\infty P_t\Delta f\,dt,\qquad
 \norm f_p\le\int_0^\infty e^{-c_p t d}\norm{\Delta f}_p\,dt
 =\frac{\norm{\Delta f}_p}{c_p d}.
\end{equation}

Heilman, Mossel and Oleszkiewicz \cite[Conjecture~1.1 and Theorems~1.2--1.3]{HMO17}
studied~\eqref{eq:smooth} for all $1<p<\infty$. They proved the conjecture
for $d=1$, and for every $d$ when $f$ takes values in $\{-1,0,1\}$.

Their complex interpolation proof for $d=1$ \cite[\S4]{HMO17} was inspired by
an argument of Fedor Nazarov,
who also pointed out this approach to the second author in private communication.
For arbitrary $d$, a direct application of H\"older's inequality to
$P_t f$ followed by $L^2$ decay and $L^r$ contractivity gives
\[
 \norm{P_t f}_p\le e^{-\theta td}\norm f_2^\theta\norm f_r^{1-\theta},
 \qquad \frac1p=\frac{\theta}{2}+\frac{1-\theta}{r},
 \quad 0<\theta<1,\quad 1\le r\le\infty.
\]
For $r=1$ or $r=\infty$, the product of norms equals $\norm f_p$
when $f$ takes values in $\{-1,0,1\}$.
Domelevo et al.\ \cite[Proposition~1.8]{DDF25} give this mixed-norm
estimate for $1<r<p<2$ and $2<p<r<\infty$.

For $2\le p<\infty$, Mendel and Naor \cite[Lemma~5.4]{MN14} adapted
Meyer's Gaussian argument \cite[p.~193]{Mey84}, which Meyer credits
to an idea of Martin Silverstein. Interpolating $L^2$ decay with
hypercontractivity, they obtained
\[
 \norm{P_t f}_p\le \exp\!\big(-c_p d\min\{t,t^2\}\big)\norm f_p,
 \qquad \norm{\Delta f}_p\ge C_p\sqrt d\,\norm f_p.
\]
Integrating the first inequality as in~\eqref{eq:integral} gives the second.
The constants depend only on $p$.

For $1<p<\infty$, put $\beta_p=\frac2\pi\arcsin(2\sqrt{p-1}/p)$.
Complex hypercontractivity gives the bounds
\[
 \norm{P_t f}_p\le \exp\!\big(-c_p d\min\{t,t^{1/\beta_p}\}\big)\norm f_p,
 \qquad \norm{\Delta f}_p\ge C_p d^{\beta_p}\norm f_p.
\]
In \cite[Theorem~11, (24)]{EI20b},
the decay factor is $((1-z)/(1+z))^d$ with $z=(\tanh(t/2))^{1/\beta_p}$.
Its negative logarithm is comparable, up to constants depending only
on $p$, to $d\min\{t,t^{1/\beta_p}\}$. Integrating as in~\eqref{eq:integral}
gives the second estimate for the full Laplacian.
Eskenazis and Ivanisvili first obtained these estimates for
$1<p\le3/2$ and $3\le p<\infty$ using Weissler's theorem \cite{Wei79}. Ivanisvili and Nazarov \cite[Corollary~1.1]{IN22}
settled the remaining complex hypercontractivity problem on the diagonal
for $3/2<p<2$ and the conjugate range $2<p<3$.
The published version of \cite{EI20b} incorporates this result.
In particular, $\beta_p>1/2$ throughout these two intervals.

Let $\gamma$ denote standard Gaussian measure on $\R^n$. In Gaussian
space we write $N$ for the nonnegative Ornstein--Uhlenbeck
operator and $P_t$ for its semigroup, so that
\[
 N=x\cdot\nabla-\sum_{j=1}^n\partial_j^2,\qquad
 P_t=e^{-tN}.
\]
A polynomial belongs to the Gaussian $d$-tail if it is orthogonal in
$L^2(\gamma)$ to every polynomial of degree $<d$.
Meyer's argument gives $\norm{Nf}_p\ge C_p\sqrt d\,\norm f_p$ on
these tails for $2\le p<\infty$. For $d=1$, Mendel and Naor
\cite[Remark~5.5, (108)]{MN14} record
Patrick Cattiaux's proof of the Gaussian heat estimate for $p=4$
in every dimension. The diffusion result of Cattiaux, Guillin and
Roberto \cite[Theorem~1.5]{CGR10} covers $2\le p<\infty$.
The semigroup theorem of Heilman, Mossel and Oleszkiewicz
\cite[Proposition~5.5]{HMO17} gives it for all $1<p<\infty$.
On the Gaussian line, Eskenazis and Ivanisvili \cite[Corollary~2]{EI23}
proved that for every $d\ge1$ and $1<p<\infty$ each $d$-tail polynomial satisfies
\[
 \norm{Nf}_p\ge C_p d\,\norm f_p,\qquad
 \norm{f'}_p\ge C_p\sqrt d\,\norm f_p.
\]

The generator bound~\eqref{eq:lower} is equivalent, up to constants, to a
Jackson-type inequality. Writing $p'=p/(p-1)$, this inequality is
\[
 \inf_{\deg h<d}\norm{g-h}_{p'} \le
 \frac{1}{C_p d}\norm{\Delta g}_{p'}
 \qquad\text{for every polynomial }g .
\]
The Gaussian analogue uses $N$ in place of $\Delta$.
For the duality argument, see Eskenazis and Ivanisvili
\cite[proof of Theorem~1]{EI23}.

\medskip
\noindent
For polynomials of degree at most $d$, the corresponding upper estimates
on the cube and in Gaussian space have the form
$\norm{\Delta f}_p\le 10d^{2-\beta_p}\norm f_p$ and
$\norm{Nf}_p\le 10d^{2-\beta_p}\norm f_p$,
respectively \cite[Theorem~14]{EI20b}, \cite[Theorem~8]{EI20a}.
On the Gaussian line Freud \cite{Fre71} proved
$\norm{f'}_p\le C_p\sqrt d\,\norm f_p$.
Eskenazis and Ivanisvili \cite[Question~3 and (13)]{EI20a} asked whether
the Gaussian bounds $\norm{\nabla f}_p\le C_p\sqrt d\,\norm f_p$ and
$\norm{Nf}_p\le C_p d\,\norm f_p$ hold in every dimension. For $2\le p<\infty$
both hold \cite[Theorem~1]{Iva26}. See also Chen, Chewi, Lu and Zhang
\cite[Theorem~1.2]{Che26} for the gradient estimate.
For $1<p<2$, the failure of the linear upper bound and the fixed-$p$
tail counterexamples in both settings were recorded in the short
note \cite{HI26}.

Very recently, for $2<p<\infty$, Cortooms \cite[Theorem~1]{Cor26}
obtained~\eqref{eq:smooth} on the cube with $c_p d$ replaced by
\[
 \frac{(p-1)d}{256p^2(1+\lfloor\log_2 d\rfloor)^2}.
\]
At $p=2$ the exact rate is $d$. Below $2$ we give counterexamples to both
\eqref{eq:lower} and \eqref{eq:smooth}.

\begin{theorem}\label{thm:cube}
Fix $1\le q<2$, $U>0$ and $\varepsilon>0$. For arbitrarily large integers
$d$ there are $n\ge d$ and a nonzero real $d$-tail $f$ on $\{-1,1\}^n$
such that, simultaneously for $1\le p\le q$ and $0\le u\le U$,
\begin{equation}\label{eq:witness}
 \norm{\Delta f}_p<\varepsilon d\,\norm f_p,\qquad
 \norm{P_{u/d}f-f}_p<\varepsilon\norm f_p.
\end{equation}
\end{theorem}

For fixed $1\le p<2$ and $u>0$, the supremum of
$\norm{P_{u/d}f}_p/\norm f_p$ over all $n,d$ and nonzero $d$-tails
is therefore $1$, by contractivity and the reverse triangle inequality.
Estimate~\eqref{eq:smooth} would bound this supremum by $e^{-c_pu}$.

The next theorem gives the corresponding counterexample in Gaussian
space, where $P_t=e^{-tN}$.

\begin{theorem}\label{thm:gauss}
For $q,U,\varepsilon$ as in Theorem~\ref{thm:cube} and arbitrarily large
integers $d$, there is a nonzero real polynomial $f$ in the Gaussian
$d$-tail on some $\R^n$ such that, simultaneously for $1\le p\le q$
and $0\le u\le U$,
\[
 \norm{Nf}_p<\varepsilon d\,\norm f_p,\qquad
 \norm{P_{u/d} f-f}_p<\varepsilon\norm f_p.
\]
\end{theorem}

Since $P_t$ is a contraction on $L^p$ for $p\ge1$, we have for $u\ge0$
\begin{equation}\label{eq:contraction}
 \norm{P_{u/d}f-f}_p
 =\norm{\int_0^{u/d}P_t\Delta f\,dt}_p
 \le\frac{u}{d}\norm{\Delta f}_p.
\end{equation}
The same estimate holds in Gaussian space with $N$ in place of $\Delta$.
We can therefore obtain both conclusions by making the generator
quotient sufficiently small.

\section{The iteration and the two transfers}\label{sec:blocks}

In the proof of Theorem \ref{thm:cube}, it suffices to consider $1<q<2$, since the Theorem for any such $q$ implies the Theorem for $q=1$.  Fix $1<q<2$ and put $I=[1,q]$.  Since $q'=q/(q-1)>2$, we can fix
\begin{equation}\label{eq:parameters}
 1<b<s<\min\{2,q'/2\},\qquad b^{-1}<\eta<1.
\end{equation}

\begin{lemma}\label{lem:lift}
For every nonzero real Gaussian $d$-tail polynomial $f$, there are an
integer $D\ge2d$ and a nonzero real Gaussian $D$-tail polynomial $g$,
possibly in a larger dimension, such that
\[
 \frac{\norm{Ng}_p}{D\,\norm g_p}
 \le\eta\,\frac{\norm{Nf}_p}{d\,\norm f_p}
 \qquad(1\le p\le q).
\]
\end{lemma}

\begin{proof}[Proof of Theorem~\ref{thm:gauss} assuming Lemma~\ref{lem:lift}]
Start with $f_0(x)=x$ on the line and $d_0=1$. Since
$Nf_0=f_0$, the initial quotient is $1$ for all $p\in I$.
Applying the lemma repeatedly gives polynomials $f_j$ in the Gaussian
$d_j$-tail with
\[
 d_j\ge2^j,\qquad
 \sup_{p\in I}\frac{\norm{Nf_j}_p}{d_j\,\norm{f_j}_p}\le\eta^j.
\]
Choose $j$ so large that $(1+U)\eta^j<\varepsilon$ and apply the Gaussian
version of~\eqref{eq:contraction}.
\end{proof}

To prove the lemma, we first pass from $f$ to a trigonometric polynomial
$F$ on a torus. We then view $F(rx)$ as a function on Gaussian space.
Dilation multiplies the leading term of the generator by $r^2$.
By changing the Gaussian variance before removing low Hermite levels,
we can raise the cutoff to $\lfloor br^2d\rfloor$, gaining a factor
of $1/b$ in the quotient. We will use the following observation to
choose all approximations uniformly in $p$.

\begin{lemma}\label{lem:grid}
If nondecreasing functions $a_j$ on $I$ converge pointwise to a continuous
function $a$, the convergence is uniform.
\end{lemma}
\begin{proof}
Choose a finite grid on $I$ on whose successive intervals the oscillation
of $a$ is less than $\delta$. Once the errors at all grid points are below
$\delta$, monotonicity bounds $a_j$ between its values at the two endpoints
of each interval, giving $\sup_I|a_j-a|\le2\delta$.
\end{proof}

For $Z\in L^q$ on a probability space, $p\mapsto\norm Z_p$ is continuous
and nondecreasing on $I$. We apply Lemma~\ref{lem:grid} to the numerator
and denominator norms separately. A strictly positive continuous
denominator has a positive minimum on $I$, so the quotients also
converge uniformly.

\paragraph{Hermite polynomials.}
We use the orthonormal Hermite polynomials
\[
 e^{tz-t^2/2}=\sum_{k\ge0}\frac{t^k}{\sqrt{k!}}h_k(z),\qquad
 h_\alpha(x)=\prod_{i=1}^n h_{\alpha_i}(x_i),\qquad
 Nh_\alpha=|\alpha|h_\alpha,
\]
where $\alpha$ is a multi-index of nonnegative integers and
$|\alpha|=\sum_i\alpha_i$. Thus a real Gaussian $d$-tail polynomial
has the form $f=\sum_{|\alpha|\ge d}c_\alpha h_\alpha$.
Fix such an $f\ne0$ as in Lemma~\ref{lem:lift}.

For an integer $M\ge\deg f$, take $n$ disjoint blocks
$Y_i=(Y_{ij})_{j=1}^M$ of independent, identically distributed, bounded
real random variables of mean zero and variance one. Replace $h_k$
in the $i$th coordinate by the elementary symmetric polynomial
\begin{equation}\label{eq:blocks}
 U_{k,M}(Y_i)
 =\sqrt{k!}\,[z^k]\prod_{j=1}^M\left(1+\frac{zY_{ij}}{\sqrt M}\right)
 =\frac{\sqrt{k!}}{M^{k/2}}
   \sum_{\substack{S\subseteq[M]\\ |S|=k}}\prod_{j\in S}Y_{ij}.
\end{equation}
Here $[z^k]$ denotes coefficient extraction. Write
\[
 f_M(Y)=\sum_\alpha c_\alpha\prod_{i=1}^n U_{\alpha_i,M}(Y_i).
\]
Each product in this sum is a linear combination of square-free
monomials of degree $|\alpha|$. Distinct such monomials are orthogonal,
since some centered variable occurs just once in their product. Hence
\[
 \E U_{k,M}^2=\frac{k!}{M^k}\binom Mk\le1,\qquad
 0<\E|f_M|^2\le\sum_\alpha|c_\alpha|^2=\norm f_{L^2(\gamma)}^2.
\]

\paragraph{Convergence of the norms.}
The formal logarithm of the product in~\eqref{eq:blocks} begins with
\[
 \frac{z}{\sqrt M}\sum_{j=1}^M Y_{ij}
 -\frac{z^2}{2M}\sum_{j=1}^M Y_{ij}^2 .
\]
For each fixed $k\ge3$ the coefficient of $z^k$ is $O_k(M^{1-k/2})$.
By the central limit theorem and the law of large numbers, the logarithms
converge jointly in distribution, through any fixed degree, to
$zG_i-z^2/2$ for independent standard Gaussians $G_i$, as $M\to\infty$. Each coefficient
of the exponential is a polynomial in finitely many of these coefficients.
The generating function thus gives joint convergence of
$U_{k,M}(Y_i)$ to $h_k(G_i)$ for $k\le\deg f$ and $1\le i\le n$.
In particular, $f_M$ converges in law to $f(G)$. The second moment
bound gives uniform integrability since
$\E[|f_M|^p\mathbf1_{\{|f_M|>K\}}]\le K^{p-2}\E|f_M|^2$.
Applying the same argument to $Nf$ and then using Lemma~\ref{lem:grid}, we get uniformly for $p\in I$
\begin{equation}\label{eq:blocklim}
 \norm{f_M}_p\longrightarrow\norm f_{L^p(\gamma)},\qquad
 \norm{(Nf)_M}_p
 \longrightarrow\norm{Nf}_{L^p(\gamma)}.
\end{equation}

\paragraph{The torus.}
Take $Y_{ij}=\sqrt2\cos\theta_{ij}$ with $\theta$ distributed according
to normalized Haar measure $\mu$ on
$\T^m=(\R/2\pi\mathbb Z)^m$, where $m=nM$. Write $F(\theta)=f_M(Y)$.
We use the \emph{positive} torus Laplacian
$\Delta_{\T}=-\sum_{j=1}^m\partial_{\theta_j}^2$, so that
$\Delta_{\T}e^{i\ell\cdot\theta}=|\ell|^2e^{i\ell\cdot\theta}$.
Expanding each product of $|\alpha|$ distinct cosines gives frequencies
with exactly $|\alpha|$ nonzero entries, all equal to $\pm1$. It follows that
\[
 \widehat F(\ell)=0\quad\text{if }|\ell|^2<d,\qquad
 \Delta_{\T}F=(Nf)_M(Y).
\]
By~\eqref{eq:blocklim}, as $M\to\infty$, uniformly for $p\in I$,
\begin{equation}\label{eq:toruslim}
 \frac{\norm{\Delta_{\T}F}_{L^p(\mu)}}{d\,\norm F_{L^p(\mu)}}
 \longrightarrow
 \frac{\norm{Nf}_{L^p(\gamma)}}{d\,\norm f_{L^p(\gamma)}}.
\end{equation}

\paragraph{The cube.}
Take instead independent uniform signs $Y_{ij}=\varepsilon_{ij}$.
Each square-free monomial is now a Walsh character of the same degree.
Thus $f_M$ is a nonzero real $d$-tail on the cube of dimension $nM$ and
$\Delta f_M=(Nf)_M$. Again by~\eqref{eq:blocklim}, uniformly for $p\in I$,
\begin{equation}\label{eq:cubelim}
 \frac{\norm{\Delta f_M}_p}{d\,\norm{f_M}_p}
 \longrightarrow
 \frac{\norm{Nf}_{L^p(\gamma)}}{d\,\norm f_{L^p(\gamma)}}.
\end{equation}

\section{Removing the low Hermite levels}\label{sec:removal}

Fix $M$ and the corresponding trigonometric polynomial $F$ of
Section~\ref{sec:blocks}. Throughout the dilation argument, unqualified norms are taken
with respect to $\gamma$ on $\R^m$. Recall~\eqref{eq:parameters}.
Let $\gamma_s$ be the centered Gaussian measure with covariance
$s\,\mathrm{Id}$ and $\Pi_j^s$ the orthogonal projection in
$L^2(\gamma_s)$ onto the span of the $h_\alpha(x/\sqrt s)$ with
$|\alpha|=j$. For a positive integer $r$, put
\[
 H_r(x)=F(rx),\qquad D=\lfloor br^2d\rfloor,\qquad
 L_r=\sum_{j<D}\Pi_j^s H_r.
\]
The choice of variance is crucial. For large $r$ the new cutoff $D$
exceeds $r^2d$, yet it lies below the mean Hermite degree of each
dilated character in $L^2(\gamma_s)$.

\paragraph{The Poisson estimate.}
For a frequency $\ell$ of $F$, write
$y=\ell\cdot x/(\sqrt s\,|\ell|)$ and $\lambda_\ell=sr^2|\ell|^2$.
Under $\gamma_s$, $y$ is standard Gaussian. The generating function gives
\[
 e^{ir\ell\cdot x}
 =e^{-\lambda_\ell/2}\sum_{j=0}^\infty
     \frac{(i\sqrt{\lambda_\ell})^j}{\sqrt{j!}}h_j(y).
\]
Rotation preserves each Hermite level, since it preserves polynomials
of degree at most $j$ and the orthogonal complement of lower degrees.
Thus $h_j(y)$ is a unit vector on level $j$ for $\gamma_s$. The squared
norm there of the character is $e^{-\lambda_\ell}\lambda_\ell^j/j!$.
For $K_\ell$ Poisson with mean $\lambda_\ell$ and $v=b/s<1$, Markov's
inequality gives
\[
 \Prob(K_\ell<D)\le v^{-D}\E v^{K_\ell}
 =\exp\big((v-1)\lambda_\ell-D\log v\big)
 \le e^{-\kappa dr^2},
 \qquad \kappa=s-b+b\log(b/s)>0.
\]
Here $|\ell|^2\ge d$ and $D\le br^2d\le v\lambda_\ell$.
Summing over the finite Fourier support of $F$ by the triangle inequality,
we obtain
\begin{equation}\label{eq:lowmass}
 \norm{L_r}_{L^2(\gamma_s)}
 \le\Big(\sum_{j=0}^{D-1}e^{-\lambda_{\ell}}\lambda_{\ell}^j/j!\Big)^{1/2}\sum_{\ell}|\widehat F(\ell)|
 \le e^{-\kappa dr^2/2}\sum_\ell|\widehat F(\ell)|.
\end{equation}

\paragraph{An exact tail for the standard Gaussian.}
Set
\[
 a=1-\frac1s,\qquad w(x)=\frac{d\gamma_s}{d\gamma}(x)
     =s^{-m/2}e^{a|x|^2/2},\qquad Q_r=w(H_r-L_r).
\]
Since $s<2$, we have $a<1/2$, so $Q_r\in L^2(\gamma)$.
For every polynomial $V$ of degree less than $D$,
\begin{equation}\label{eq:tail}
 \int Q_r V\,d\gamma=\int(H_r-L_r)V\,d\gamma_s=0.
\end{equation}
This proves the exact cancellation of all standard Hermite levels below $D$.

For $Z\in L^2(\gamma_s)$, write $|wZ|^q=(w|Z|^2)^{q/2}w^{q/2}$.
H\"older's inequality then gives, for all $p\in I$,
\begin{equation}\label{eq:weightbound}
 \norm{wZ}_p\le\norm{wZ}_q
 \le \norm Z_{L^2(\gamma_s)}
 \left(\int w^{q/(2-q)}\,d\gamma\right)^{(2-q)/(2q)} .
\end{equation}
The integral is finite precisely when $aq/(2-q)<1$, equivalently
$s<q'/2$. This is the reason for the restriction in~\eqref{eq:parameters}.

\paragraph{The generator of the discarded part.}
Since $\nabla w=axw$ and $\sum_{j=1}^m\partial_j^2 w=(am+a^2|x|^2)w$,
the product rule gives (for smooth $Z$)
\begin{equation}\label{eq:weighted}
 w^{-1}N(wZ)=-\sum_{j=1}^m\partial_j^2 Z
   +(1-2a)x\cdot\nabla Z+\big(a(1-a)|x|^2-am\big)Z.
\end{equation}
For $h_\alpha^s(x)=h_\alpha(x/\sqrt s)$ the recurrences are
\[
 \partial_j h_\alpha^s=\sqrt{\alpha_j/s}\,h_{\alpha-e_j}^s,\qquad
 x_j h_\alpha^s=\sqrt s\left(
   \sqrt{\alpha_j+1}\,h_{\alpha+e_j}^s
   +\sqrt{\alpha_j}\,h_{\alpha-e_j}^s\right),
\]
with terms of negative index omitted. By orthogonality, on polynomials
of degree at most $D$ the respective $L^2(\gamma_s)$ operator norms
are at most $\sqrt{D/s}$ and $2\sqrt{s(D+1)}$. Starting with $L_r$ of
degree $<D$, each term in~\eqref{eq:weighted} uses at most two such
operations. Applying~\eqref{eq:weightbound} and~\eqref{eq:lowmass} gives
\begin{equation}\label{eq:discard}
 \sup_{p\in I}\big(\norm{wL_r}_p+\norm{N(wL_r)}_p\big)
 \le C_{m,s,q}(D+1)\norm{L_r}_{L^2(\gamma_s)}
 \longrightarrow0
\end{equation}
as $r\to\infty$, since $D\le br^2d$.

\section{The gain from dilation}\label{sec:gain}

For $Z=H_r$, the second derivatives in~\eqref{eq:weighted} contribute
$r^2(\Delta_{\T}F)(rx)$. The remaining terms involve at most one
derivative of $F$. Since $F$ and its first derivatives are bounded and
$w(1+|x|^2)\in L^q(\gamma)$, we have
\begin{equation}\label{eq:mainerror}
 \sup_{p\in I}\norm{N(wH_r)-r^2w(\Delta_{\T}F)(r\,\cdot)}_p
 \le C_{F,m,s,q}(r+1).
\end{equation}

For $X$ of law $\gamma_\tau$, $\tau>0$, the law of $rX$ modulo $2\pi$
converges weakly to $\mu$ as $r\to\infty$. Indeed, its Fourier coefficients
$e^{-\tau r^2|\ell|^2/2}$ tend to zero for every $\ell\ne0$ and
trigonometric polynomials are uniformly dense in $C(\T^m)$.
For each $p\in I$ we have $pa<1$ and
\[
 w^p\,d\gamma=\norm w_p^p\,d\gamma_{\tau},
 \qquad \tau=(1-pa)^{-1}.
\]
Apply the weak convergence to $|F|^p$ and $|\Delta_{\T}F|^p$.
Using~\eqref{eq:discard} and~\eqref{eq:mainerror} we obtain
\begin{equation}\label{eq:normlimits}
 \norm{Q_r}_p\longrightarrow\norm w_p\norm F_{L^p(\mu)},
 \qquad
 r^{-2}\norm{NQ_r}_p\longrightarrow
       \norm w_p\norm{\Delta_{\T}F}_{L^p(\mu)} .
\end{equation}
The limits are continuous in $p$ and the first one is strictly positive
since $F\ne0$. Applying Lemma~\ref{lem:grid} to the two norms on the
left gives uniform convergence on $I$. As $D/r^2\to bd$,
the common factor $\norm w_p$ cancels and we obtain
\begin{equation}\label{eq:dilationlim}
 \frac{\norm{NQ_r}_p}{D\,\norm{Q_r}_p}
 \longrightarrow
 \frac1b\,\frac{\norm{\Delta_{\T}F}_{L^p(\mu)}}{d\,\norm F_{L^p(\mu)}}
 \qquad\text{uniformly for }p\in I.
\end{equation}

\paragraph{Returning to polynomials.}
Fix $r$ large enough that $Q_r\ne0$. Both $Q_r$ and the differential
expression $NQ_r$ belong to $L^2(\gamma)$, since their absolute values
are bounded by $w$ times a polynomial in $|x|$ and $2a<1$.
Gaussian integration by parts gives
\[
 \langle NQ_r,h_\alpha\rangle_{L^2(\gamma)}
 =|\alpha|\langle Q_r,h_\alpha\rangle_{L^2(\gamma)}.
\]
The boundary terms vanish by Gaussian decay, as the first derivatives
of $Q_r$ obey the same type of bound. Parseval's identity therefore puts
$Q_r$ in the domain of the $L^2$ generator. In view of~\eqref{eq:tail},
the polynomials $S_J=\sum_{j=D}^J\Pi^1_j Q_r$ satisfy
\[
 \norm{S_J-Q_r}_2^2+\norm{NS_J-NQ_r}_2^2
 =\sum_{j>J}(1+j^2)\norm{\Pi^1_j Q_r}_2^2\longrightarrow0.
\]
These errors dominate the corresponding $L^p(\gamma)$ errors for every
$p\in I$. Since $\norm{Q_r}_p\ge\norm{Q_r}_1>0$, the real $D$-tail
polynomials $S_J$ are nonzero for large $J$, and
\begin{equation}\label{eq:trunclim}
 \lim_{J\to\infty}\frac{\norm{NS_J}_p}{D\,\norm{S_J}_p}
 =\frac{\norm{NQ_r}_p}{D\,\norm{Q_r}_p}
 \qquad\text{uniformly for }p\in I.
\end{equation}

\begin{proof}[Proof of Lemma~\ref{lem:lift}]
By~\eqref{eq:trunclim}, \eqref{eq:dilationlim} and~\eqref{eq:toruslim},
\[
 \lim_{M\to\infty}\lim_{r\to\infty}\lim_{J\to\infty}
 \frac{\norm{NS_J}_p}{D\,\norm{S_J}_p}
 =\frac1b\,\frac{\norm{Nf}_p}{d\,\norm f_p}.
\]
Each limit is uniform on $I$ with the outer parameters fixed.
The quotient for $f$ has a positive minimum there, since $Nf\ne0$.
As $\eta>1/b$, we can choose $M$, then $r$ with $D\ge2d$, and finally
$J$ so that the total error is less than $(\eta-1/b)$ times this minimum.
The polynomial $g=S_J$ then satisfies the required inequality for every
$p\in I$.
\end{proof}

\begin{proof}[Proof of Theorem~\ref{thm:cube}]
Put $\delta=\varepsilon/(1+U)$. The Gaussian iteration gives arbitrarily
large $d$ and nonzero real Gaussian $d$-tail polynomials $f$ with
$\norm{Nf}_p<(\delta/2)d\,\norm f_p$ for all $p\in I$.
By~\eqref{eq:cubelim}, a single $M$ gives a nonzero real Walsh $d$-tail
$f_M$ with $\norm{\Delta f_M}_p<\delta d\,\norm{f_M}_p$ throughout $I$.
Now~\eqref{eq:contraction} gives~\eqref{eq:witness} for $p\in I$ and $0\le u\le U$.
\end{proof}

\paragraph{One sequence for all exponents below two.}
For each $j\ge1$ take $q_j=2-1/(j+1)$. By the iteration and transfer
above, we can choose $d_j\ge2^j$ and a nonzero Walsh $d_j$-tail $f_j$
with $\norm{\Delta f_j}_p<d_j\norm{f_j}_p/j$ on $[1,q_j]$.
For every $1\le q<2$ and $U>0$, \eqref{eq:contraction} gives
\[
 \sup_{\substack{1\le p\le q\\0\le u\le U}}
 \frac{\norm{P_{u/d_j}f_j-f_j}_p}{\norm{f_j}_p}
 \le\frac Uj\qquad\text{once }q_j\ge q.
\]
The Gaussian polynomials before transfer satisfy the same estimate
for the Ornstein--Uhlenbeck semigroup. Uniformity up to $2$ is impossible in either setting.
For example, on the cube, for each $u>0$ and each nonzero $d$-tail $f$,
continuity and orthogonality give
\[
 \lim_{p\uparrow2}\frac{\norm{P_{u/d}f-f}_p}{\norm f_p}
 =\frac{\norm{P_{u/d}f-f}_2}{\norm f_2}\ge1-e^{-u}.
\]

\paragraph{Acknowledgments.}
S.H. acknowledges support from NSF grant CCF AF 2448108.
P.I. acknowledges partial support from NSF CAREER award DMS-2152401,
NSF award DMS-2554183, and a Humboldt Research Fellowship for Experienced
Researchers. This work was funded by a Simons Foundation International grant
administered by the Simons Foundation [SFI-MPS-SFM-00010518, P.I.].
The counterexamples were generated by artificial intelligence.

\clearpage
\pdfbookmark[1]{References}{bibliography}
\end{document}